\documentclass[11pt,reqno]{amsart}

\usepackage[T1]{fontenc}
\usepackage{lmodern}
\usepackage{mathtools,amssymb}
\usepackage[letterpaper,hmargin=1.1in,vmargin=1in,headheight=15pt]{geometry}
\usepackage[expansion=false]{microtype}
\usepackage[bookmarksnumbered,hidelinks]{hyperref}
\hypersetup{pdftitle={A heat-flow proof of the Rudolph-Johnson theorem},
  pdfauthor={Hang Zhao},
  pdfsubject={Entropy dissipation and common invariant measures on the circle}}

\allowdisplaybreaks[1]
\numberwithin{equation}{section}
\newtheorem{theorem}{Theorem}[section]
\newtheorem{proposition}[theorem]{Proposition}
\newtheorem{lemma}[theorem]{Lemma}
\newtheorem{corollary}[theorem]{Corollary}

\newcommand{\T}{\mathbb T}
\newcommand{\R}{\mathbb R}
\newcommand{\Z}{\mathbb Z}
\newcommand{\dd}{\,\mathrm{d}}
\newcommand{\J}{\mathcal J}
\newcommand{\av}{\mathcal A}
\newcommand{\ee}[1]{e^{2\pi i #1}}
\newcommand{\push}[1]{(T_{#1})_*}
\newcommand{\norm}[1]{\lVert #1\rVert}

\title{A heat-flow proof of the Rudolph--Johnson theorem}
\author{Hang Zhao}
\address{School of Mathematics and Big Data, Neijiang Normal University,\newline Neijiang, Sichuan 641100, China}

\email{\href{mailto:hangzhao@njtc.edu.cn}{hangzhao@njtc.edu.cn}}

\urladdr{\href{https://orcid.org/0009-0003-2445-3477}{0009-0003-2445-3477}}
\date{}



\begin{document}

\begin{abstract}
In this paper,  we consider multiplication on the circle by two multiplicatively independent positive integers. For every common invariant probability measure,   we prove an identity relating entropy to Fisher information. This identity gives a heat-flow proof of the classical Rudolph–Johnson rigidity theorem. We also reformulate Furstenberg’s measure conjecture in terms of the heat equation.
\end{abstract}

\maketitle

\section{Introduction}\label{sec:intro}

 Suppose a  nonatomic probability measure  on the circle  is invariant under doubling and tripling, Furstenberg conjectured that it must be  Lebesgue measure~ \cite{Furstenberg,Lyons}. For multiplication by two coprime integers greater than one, Rudolph \cite[Theorem~4.9]{Rudolph}
proved that a jointly ergodic common invariant probability measure is Lebesgue measure if either map has positive entropy.
Johnson \cite[Theorem~A]{Johnson} extended this result to all multiplicatively independent pairs.
  We refer to  Parry \cite{Parry} and Hochman and Shmerkin \cite[Section~10.5]{HS} for other proofs.

Let $\lambda$ be Lebesgue probability measure on $\T\coloneqq\R/\Z$. For integers $r\ge1$, set $T_rx\coloneqq rx\pmod 1$.
Fix \textbf{multiplicatively independent} integers  $p$, $ q\ge 2$, that is, $\log q/\log p\notin\mathbb Q$.
A common invariant probability measure $\mu$ is \textbf{jointly ergodic} if every Borel set $E$ with $T_p^{-1}E=T_q^{-1}E=E$ modulo $\mu$
has $\mu(E)=0$ or $1$.

For a probability measure $\mu$ on $\T$, set
$$
 c\coloneqq\sup\{\gamma\in[0,1]:\mu\ge\gamma\lambda\},\qquad \alpha_r\coloneqq\frac{h_\mu(T_r)}{\log r}.
$$
 Suppose  $r\ge2$ and $T_r$ preserves $\mu$. Then  $h_\mu(T_r)$  is the \textbf{measure entropy} of $T_r$, and  $\alpha_r$ is the 
\textbf{normalized entropy} of $T_r$.

By the Rudolph--Johnson theorem as stated by Bourgain, Lindenstrauss, Michel and Venkatesh
\cite[Section~1.2 and Theorem~1.3]{BLMV}, every common invariant probability measure satisfies $\mu\ge\alpha_p\lambda$.
 Thus $\alpha_p\le c$, then  Concavity of entropy gives $c\le \alpha_p$, so $\alpha_p=\alpha_q=c.$  
Burton and Juschenko \cite[Corollary~1.7]{BJ} bound $c$ from below in terms of the upper entropy dimension of $\mu$.

 We prove  $\alpha_p=\alpha_q=c$ directly from the heat equation without using any rigidity theorem.
Let $u$ solve $\partial_tu=\partial_{xx}u$ with initial measure $\mu$. This means that $u(t,x)\,dx\to\mu$ weakly as $t\downarrow0$.
Write $u_t\coloneqq u(t,\cdot)$. Define  its \textbf{Fisher information} by $I(t)$. Set
$$
 I(t)\coloneqq\int_{\T}\frac{|\partial_xu_t|^2}{u_t}\dd x,\qquad \J_u(t)\coloneqq2tI(t)\qquad(t>0).
$$
Fix $u$,  write $\J(t):=\J_u(t)$.
On the line, $2t$ is the variance of the Gaussian heat kernel. Guionnet and Shlyakhtenko \cite[preprint, Section~4, (8)]{GS}
relate entropy dimension to logarithmic averages of $2tI(t)$ in that setting.

\begin{theorem}\label{thm:main}
Let $\mu$ be a common invariant probability measure for $T_p$ and $T_q$.
Then $\lim_{t\downarrow 0}\J(t)$  exists, and
\begin{equation}\label{BourId}
 \alpha_p=\alpha_q=c
 =1-\sup_{t>0}\J(t)
 =1-\lim_{t\downarrow0}\J(t).
\end{equation}
\end{theorem}

 Equation \eqref{BourId} implies  Rudolph--Johnson theorem.

\begin{corollary}[\textbf{Rudolph--Johnson}]\label{cor:RJ}
Let $\mu$ be a jointly ergodic common invariant probability measure for $T_p$ and $T_q$.
Then either $\mu=\lambda$   or  $h_\mu(T_p)=h_\mu(T_q)=0$.
\end{corollary}

To prove Theorem~\ref{thm:main}, we set $\J_*\coloneqq\sup_{t>0}\J(t)$ and show that
\begin{equation}\label{chain}
 \alpha_r\le1-\J_*\le c\le\alpha_r
 \qquad(r=p,q).
\end{equation}
The first inequality follows from conditional entropy and multiplicative independence, and the last from concavity of entropy.
For the middle inequality, we compare two heat flows.   This gives  $u_t(x)\ge1-\J_*$ for all $t>0$ and $x\in\T$.

Suppose the common invariant probability measure  has no atoms.  Can $\J(t)$ tend to 1 as $t \downarrow 0$? A negative answer is equivalent  to Furstenberg's measure conjecture.   We now state the problem using only the heat equation: Let $u$ be a   smooth positive function on $(0,\infty)\times\T$ satisfying
\begin{equation}\label{class}
 \begin{aligned}
 \partial_tu& =\partial_{xx}u,\qquad \int_{\T}u(t,x)\dd x=1,\\
 u(r^2t,x)&=\frac1r\sum_{j=0}^{r-1}u\left(t,\frac{x+j}{r}\right),
 \qquad r\in\{p,q\},\quad t>0,\quad x\in\T .
 \end{aligned}
\end{equation}
Set
$$
 A_u(t)\coloneqq\sqrt{8\pi t}\int_{\T}u(t,x)^2\dd x.
$$
Then $A_u(t)\to0$ as $t\downarrow0$ if and only if the initial measure has no atoms.

\begin{samepage}
\begin{proposition}[\textbf{Furstenberg's conjecture}]\label{prop:equiv}
The following three statements are equivalent.
\begin{enumerate}
\item[\normalfont (i)] $\lambda$ is the only nonatomic common invariant probability measure for $T_p$ and $T_q$.
\item[\normalfont (ii)]  Suppose $u$ solves  \eqref{class},  and $A_u(t)\to 0$ as $t \downarrow0$. Then we have  $u\equiv 1.$
\item[\normalfont (iii)] No solution of \eqref{class} satisfies
\begin{equation}\label{limits}
 \lim_{t\downarrow0}A_u(t)=0,\qquad \lim_{t\downarrow0}\J_u(t)=1.
\end{equation}
\end{enumerate}
\end{proposition}
\end{samepage}

We will  prove Proposition~\ref{prop:equiv} in Section~\ref{sec:conjecture}.  
For $p=2$ and $q=3$, Burton and Panangaden \cite{BP} reformulated the conjecture using complex analysis and operator algebras.

\section{Entropy dissipation for a single multiplication map}\label{sec:digits}
In this section,  we bound entropy dissipation along the heat flow in terms of the entropy of one  multiplication map.   
For $t>0$, let $G_t(z)\coloneqq(4\pi t)^{-1/2}e^{-z^2/(4t)}$ on $\R$. Its periodization is the \textbf{heat kernel} on $\T$,
$$
 K_t(x) \coloneqq \sum_{m\in\Z}G_t(x+m)
 =\sum_{k\in\Z}e^{-4\pi^2k^2t}\ee{kx}.
$$
For a finite Borel measure $\nu$ on $\T$ and $f\in L^1(\T)$, set $P_t\nu\coloneqq K_t*\nu$ and $P_tf \coloneqq P_t(f\,dx)$.
We call  $(P_t)_{t> 0}$   the \textbf{heat semigroup}. We have $P_t\nu\in C^\infty(\T)$ and $P_sP_t=P_{s+t}$ for $s,t>0$.

For $0<\delta<1/2$,
$$
 \int_{\T}K_t(x)\dd x=1,\qquad
 \int_\delta^{1-\delta}K_t(x)\dd x\le\int_{|z|\ge\delta}G_t(z)\dd z\longrightarrow0\qquad(t\downarrow0).
$$
For $f\in C(\T)$, we have
$$
 \norm{P_tf-f}_\infty
 \le\sup_{\substack{x\in\T\\ |z|\le\delta}}|f(x-z)-f(x)|
 +2\norm{f}_\infty\int_\delta^{1-\delta}K_t(z)\dd z.
$$
Let $t\downarrow  0$ and  $\delta\downarrow 0$. Since $f$ is uniformly continuous, then  $P_t f\to f$ uniformly.  
 For  $u_t=P_t\mu$,  symmetry of $K_t$ then gives 
$$
 \int_{\T}fu_t \dd x=\int_{\T}P_tf\dd\mu \longrightarrow \int_{\T}f\dd\mu
 \qquad\text{as }t  \downarrow    0.
$$

Since $P_t \lambda=1$, $\mu\ge\gamma  \lambda$ implies $u_t \ge \gamma$ for all $t>0$.    
Conversely, if $u_t\ge\gamma$ for all $t>0$,   for every nonnegative $f\in C(\T)$,
$$
 \int_{\T}f\dd\mu= \lim_{t\downarrow 0}\int_{\T}fu_t\dd x\ge\gamma \int_{\T}f\dd  \lambda.
$$
Thus $\mu\ge\gamma  \lambda$, so
\begin{equation}\label{weight}
 c=\sup\{\gamma\in[0,1]:\mu\ge\gamma \lambda\}=\inf_{t>0}\min_{x\in\T}u_t(x).
\end{equation}

Let $D(t)\coloneqq\int_{\T}u_t \log u_t \dd x$ be the \textbf{relative entropy} of $u_t\,dx$ with respect to $\lambda$.
Since $u_t$ is smooth and positive, integration by parts gives
$$
 D'(t)=\int_{\T}(1+\log u_t)\partial_{xx} u_t\dd x
 =-\int_{\T}\frac{|\partial_xu_t|^2}{u_t}\dd x=-I(t).
$$
Hence
\begin{equation}\label{diss}
 D(a)-D(b)= \int_a^b  I(t)  \dd t= \frac12\int_a^b  \J(t)\frac{dt}{t} \qquad(0<a<b).
\end{equation}

\begin{proposition}\label{prop:digit}
Let $r\ge2$ be an integer and $\mu$ a $T_r$-invariant probability measure on $\T$. Then $c\le\alpha_r$ and
\begin{equation}\label{step}
 D(t)-D(r^2t)\le\log r-h_\mu(T_r)\qquad(t>0).
\end{equation}
\end{proposition}

\begin{proof}
Identify $\T$ with $[0,1)$. Let $X\sim\mu$ and set
$$
 A_i\coloneqq \lfloor rT_r^iX\rfloor \quad(i\ge0),\qquad Y\coloneqq T_rX .
$$
By invariance, $Y\sim\mu$ and $(A_i)_{i\ge0}$ is stationary. The first $n$  base-$r$ digits give
$$
 X\in[k/r^n,(k+1)/r^n),\qquad k\coloneqq \sum_{j=0}^{n-1}r^{n-1-j} A_j.
$$
Notice that these  intervals generate the Borel  $\sigma$-algebra on $[0,1)$.  By  the Kolmogorov--Sinai theorem   ~\cite[Theorem~4.10]{Walters}, we have 
$$
h_\mu(T_r) = \lim_{n\to \infty}\frac1n H(A_0,\ldots, A_{n-1}).
$$
For $c<1$,   write $\mu=c\lambda+(1-c)\rho$ with $\rho \coloneqq (\mu-c\lambda)/ (1-c)$.
Each  interval has $\lambda$-measure  $r^{-n}$, so by using  concavity of entropy,  $H(A_0,\ldots,  A_{n-1})\ge cn\log r$.
For $c=1$, it is trivial.  Divide by $n\log r$   and let $n\to\infty$, we have $c\le      \alpha_r$.

We use the chain rule as in \cite[Theorem~4.6]{Walters}, then  stationarity  gives
$$
H(A_0,\ldots,  A_{n-1})  =\sum_{i=0}^{n-1}H(A_0\mid A_1,\ldots,A_i),
$$
where the first term is $H(A_0)$. Since   $A_i=\lfloor rT_r^{i-1}Y  \rfloor$ for $i\ge  1$ and $Y= \sum_{i\ge1} r^{-i}A_i$,
we have $\sigma(A_1,\ldots,A_i) \uparrow   \sigma(Y)$. By martingale convergence, for $0\le   j<r$,
$$
 \mathbb P(A_0= j \mid A_1,\ldots, A_i)\longrightarrow     \mathbb P(A_0=j \mid Y)
 \quad\text{almost surely}.
$$
Entropy on $r$ symbols is continuous and bounded by $\log r$. Bounded convergence and Ces\`aro averaging give
$$
 H(A_0\mid A_1,\ldots,A_i) \longrightarrow H(A_0\mid Y),  \qquad h_\mu(T_r)=H(A_0\mid Y).
$$


For $0\le j<r$, set $\iota_j(y)\coloneqq(y+j)/r$ on $[0,1)$ and $w_j(y)\coloneqq\mathbb P(A_0=j\mid Y=y)$ for $\mu$-almost every $y$.
We use $0\log0\coloneqq0$. Since $X=\iota_{A_0}(Y)$, conditioning on $Y$ gives
$$
 \mu=\sum_{j=0}^{r-1}(\iota_j)_*(w_j\mu),   \qquad
 h_\mu(T_r)=-\int_{\T}\sum_{j=0}^{r-1}w_j\log w_j\dd\mu .
$$
Let $\zeta\coloneqq r^{-1}\sum_{j=0}^{r-1}(\iota_j)_*\mu$. The branch images are disjoint, so $\mu\ll\zeta$ and
$f\coloneqq d\mu/d\zeta$ satisfies $f(\iota_j(y))=rw_j(y)$ for $\mu$-almost every $y$. Thus $0\le f\le r$ holds $\zeta$-almost everywhere, and
\begin{equation}\label{brancheq}
 \int_{\T}f\log f\dd\zeta
 =\int_{\T} \sum_{j=0}^{r-1}w_j(y)\log(rw_j(y))\dd\mu(y)
 =\log r-h_\mu(T_r).
\end{equation}

For $v\in C(\T)$, set $\av_r v(x)\coloneqq r^{-1}\sum_{j=0}^{r-1}v(x+j/r)$. For any probability measure $\nu$ on $\T$,
\begin{equation}\label{scale}
 \av_r P_t\nu(x)= \big(P_{r^2t}(\push r\nu)\big)(rx).
\end{equation}
The  operator  $\av_r$ retains  only frequencies in  $r\mathbb Z$.   With $\widehat\nu(k)   \coloneqq\int_{\T}e^{-2\pi i kx}\dd\nu(x)$, we have
$$
 \av_r P_t\nu(x)=\sum_{k\in\Z}e^{-4\pi^2r^2k^2t}  \widehat\nu(rk)\ee{rkx},
 \qquad \widehat\nu(rk)  =\widehat {\push r\nu}(k).
$$

Since $\push r\mu=\mu$ and the preimages  of $T_ry$ are $y+j/r$,   we have
$$
 \int_{\T}v\dd   \zeta
 =\int_{\T}\frac 1 r\sum_{j=0}^{r-1}v(\iota_j(T_ry))  \dd\mu(y)
 =\int_{\T} \av_r v\dd\mu.
$$
Taking $v(y) \coloneqq  K_t(x-y)$ and  using \eqref{scale}, we get
$$
 v_t(x)\coloneqq P_t\zeta(x)=\av_r u_t(x)=u_{r^2t}(rx).
$$
Since $\log v_t$ is $1/r$-periodic,  and the map   $T_r$ preserves $\lambda$,
$$
 \int_{\T} u_t \log v_t\dd x
 =\int_{\T} (\av_r  u_t)\log v_t\dd x
 =\int_{\T}v_t  \log v_t\dd x = D(r^2t).
$$
Under the probability measure $K_t(x-y)  \dd\zeta(y)/v_t(x)$, $f$ has mean $u_t(x)/v_t(x)$.
 Apply Jensen's inequality  to  $z\log z$, 
$$
 u_t(x)\log \frac{u_t(x)}{v_t(x)}
 \le\int_{\T}K_t(x-y)f(y)\log f(y)\dd\zeta(y).
$$
Integrating in $x$,  recall that \eqref{brancheq} and $\int_{\T}K_t \dd x=1$,  then we have 
$$
 D(t)-D(r^2t)=\int_{\T}u_t\log  \frac{u_t}{v_t}\dd x
 \le\int_{\T}  f\log f\dd\zeta=\log r- h_\mu(T_r).
$$
Hence we have proved this   proposition.
\end{proof}

\section{Common invariant measures and the small-time limit}\label{sec:scale}
In this section, we use the property of multiplicative independence,  to establish the small-time limit and the first inequality in \eqref{chain}.      Set $\mathcal S \coloneqq\{p^iq^j:i,j\in\Z_{\ge0}\}$. Since $T_{p^iq^j}=T_p^i \circ T_q^j$, every common invariant measure is $T_s$-invariant for $s\in\mathcal S$.     For completeness,  we give a proof of the following  well-known lemma.

\begin{lemma}[\bf{Furstenberg}]\label{lem:gaps}
For every $\eta>0$, there exists $R_0(\eta)\ge1$ such that
\begin{equation}\label{gaps}
 [R,(1+\eta)R]\cap\mathcal S\ne\varnothing\qquad(R\ge R_0(\eta)).
\end{equation}
\end{lemma}

\begin{proof}
List $\mathcal S$ as $s_1 < s_2< \cdots$. Since $p$ and $q$ are multiplicatively independent,  $\mathcal S$ is not contained in the powers of some  single integer.
Hence $s_{n+1}/s_n\to1$ by Furstenberg's lemma \cite[Lemma~IV.1, p.~47]{Furstenberg}.
Take  the smallest $n_0$ for which  $s_{n+1}\le (1+\eta) s_n$ whenever  $n\ge n_0$. Set $R_0(\eta)\coloneqq s_{n_0}$.
For $R\ge R_0 (\eta)$ and $n\coloneqq \max\{j:s_j\le R\}$,
$$
 R<s_{n+1}\le  (1+\eta)s_n \le(1+\eta)R.
$$
\end{proof}

Now we are ready  to prove:
\begin{proposition}\label{prop:limit}
Let $\mu$ be a common invariant probability measure for $T_p$ and $T_q$. Then
\begin{equation}\label{full}
 \lim_{t\downarrow 0}\J(t)=\J_*,  \quad \alpha_r\le1-\J_*\quad (r=p, q).
\end{equation}
\end{proposition}

\begin{proof}
Fix $t>0$ and $s\in \mathcal S$ with $s\ge2$. By \eqref{scale}, $\av_su_t(x)=u_{s^2t}(sx)$.  Let us apply  the Cauchy--Schwarz inequality to  $\sqrt{u_t}$ and $\partial_xu_t/\sqrt{u_t}$ at the $s$ translates.  This gives
$$
 \frac{|\partial_x\av_su_t|^2}{\av_su_t} \le \av_s \left(\frac{|\partial_xu_t|^2}{u_t}\right).
$$
 Since both $T_s$ and  translations preserve $\lambda$,  integrating gives 
$$
 s^2 I(s^2t)= \int_{\T}\frac{s^2|(\partial_xu_{s^2t}) (sx)|^2}{u_{s^2t}(sx)} \dd x
 \le\int_{\T}\av_s \left(\frac{|\partial_xu_t|^2}{u_t}\right) \dd x=I(t).
$$
Multiplying by   $2t$ gives
\begin{equation}\label{monotone}
 \J(s^2t)\le \J(t)\quad(t>0,\ s\in\mathcal S).
\end{equation}
This  is an equality when  $s=1$.

Fix $v, \varepsilon>0$. Since $u$ is smooth and positive,  $\J$ is continuous.  Take $\eta>0$ such that
$\J(w)\ge\J(v)- \varepsilon$ for $v\le w \le(1+\eta)^2v$.
Set $t_0\coloneqq v/R_0(\eta)^2$. If $0<t<t_0$, then $R\coloneqq    \sqrt{v/t}>R_0(\eta)$.
By \eqref{gaps}, $s\coloneqq  \min(\mathcal S\cap[R,(1+\eta)R])$ exists and $v\le s^2t\le(1+\eta)^2v$.   Thus \eqref{monotone} gives
\begin{equation}\label{alltimes}
 \J(t)\ge\J(s^2t)\ge\J(v)-\varepsilon\qquad(0<t<t_0).
\end{equation}
In particular,
$$
 \liminf_{t\downarrow0}\J(t)\ge\J(v)-\varepsilon.
$$
For $r=p,q$ and $0<a<t_0/r^2$, we have $[a,r^2a]\subset(0,t_0)$.
Then \eqref{alltimes}, \eqref{diss} and \eqref{step} give
$$
 \J(v)-\varepsilon
 \le\frac1{2\log r}\int_a^{r^2a}\J(t)\frac{\dd t}{t}
 =\frac{D(a)-D(r^2a)}{\log r}\le1-\alpha_r.
$$
Now, let $\varepsilon \downarrow  0$,  then take the supremum over $v >0 $ in both bounds, we have
$$
 \liminf_{t\downarrow0}\J(t)\ge\J_*,\qquad \J_*\le1-\alpha_r.
$$
Since $\J(t)\le\J_*$, this proves \eqref{full}.
\end{proof}

\section{A pointwise lower bound for the heat flow}\label{sec:comparison}
In this section, we will prove Theorem~\ref{thm:main} and Corollary~\ref{cor:RJ}.  
By Equation \eqref{weight},  $1-\J_* \le c$ in \eqref{chain} equals  to $u_\tau(x) \ge 1-\J_*$ for all $\tau>0$ and  $x\in\T$.

\begin{proposition}\label{prop:finite}
Let $\mu$ be a probability measure on $\T$.    Fix $\tau,N>0$ and an integer $M\ge2$.
Let $s_1, \ldots, s_M$ be positive integers satisfying
\begin{equation}\label{sep}
 jN\le s_j\le(j+\tfrac12)N\qquad(1\le j\le M).
\end{equation}
Set
$$
b\coloneqq \frac{\tau}{8N^2},\qquad a  \coloneqq  \frac{b}{M^2},\qquad L \coloneqq \log M
$$
and, for $y\in\T$,
$$
B(y) \coloneqq \min_{x\in\T}\frac1M \sum_{j=1}^M K_\tau(x-s_jy).
$$
Then is  an absolute constant $C\ge 1 $, such that
\begin{equation}\label{finite}
 L\left(1-\int_{\T}B\dd\mu\right)
 \le\int_a^b I(t) \dd t+\log\!\big(C(1+\tau^{-1}) \big).
\end{equation}
\end{proposition}

\begin{proof}
\emph{Comparison of two heat flows.}
For $g\in C(\T)$ with $g>0$, set $v_a \coloneqq g$ and $v_t\coloneqq   P_{t-a}g$ for $a<t\le b$. Let
$$
 R(t)\coloneqq \int_{\T}u_t\log\frac {u_t} {v_t}\dd y\qquad(a\le t\le b).
$$
For $a<t<b$, we omit the time variable. By directly calculations, we have 
\begin{align*}
 R'(t)
 &=\int_{\T}\left(u_{yy}\left(1+\log\frac uv\right)-\frac uv v_{yy}\right)\dd  y\\
 &=-\int_{\T}u_y\left(\frac{u_y}{u}-\frac{v_y}{v} \right)\dd y
   +\int_{\T}  \left(\frac{u_y}{v}-\frac{uv_y} {v^2}\right)v_y\dd y\\
 &=-\int_{\T}u \left|\partial_y\log \frac uv\right|^2\dd y.
\end{align*}
The boundary terms vanish by periodicity.   Integrating from  $a+\varepsilon$ to $b$ for $0<\varepsilon<b-a$ gives
$$
 R(a+\varepsilon)-R(b)
 =\int_{a+ \varepsilon}^b\!\int_{\T}u_t\left|\partial_y\log \frac{u_t}{v_t}\right|^2\dd y\dd t.
$$
As $\varepsilon \downarrow   0$, $(u_{a+\varepsilon},v_{a+\varepsilon})\to(u_a,g)$ uniformly.  Notice that  $u_a$ and  $g$ are  positive, so $R(a+ \varepsilon)\to R(a)$.
The integrand is  nonnegative, so we use  monotone convergence  theorem on the right hand.    With $R(t)=D(t)-\int_{\T}u_t\log v_t\dd y$, \eqref{diss} now gives

\begin{equation}\label{relative}
 \int_{\T}u_a\log g\dd y+
 \int_a^b\!\int_{\T}u_t\left|\partial_y\log \frac{u_t}{v_t}\right|^2\dd y\dd t
 =\int_a^b I(t)\dd t+ \int_{\T}u_b\log v_b\dd y .
\end{equation}

\smallskip

\noindent\emph{Initial value.}

We now  construct a positive function $g\in C(\T)$, satisfying   $P_a(\log g)\ge L(1-B)$.
Since $P_a1 =1$, it suffices to find $F\in C(\T)$ with $P_aF\le B$ and set $g\coloneqq e^{L(1-F)}$.

By  using \eqref{sep}, $s_j\le 2MN$ and $as_j^2\le4aM^2N^2=\tau/2$. Set
$$
 \theta_j\coloneqq \tau-as_j^2\ge \tau/2,\quad
 F_x(y)\coloneqq\frac1M\sum_{j=1}^M  K_{\theta_j}(x-s_jy),\quad
 F(y)\coloneqq  \min_{x \in\T}F_x(y).
$$
The sums  in the definitions of $F$ and $B$ are uniformly continuous on $\T^2$, therefore    their minima over $x$ are continuous in $y$. Moreover, $0\le F(y)\le\int_{\T}F_x(y)\dd x=1$.

We first  calculate $P_a F_x$ for fixed $x\in\T$.  Since
$$
 P_a[e^{-2\pi i ks_j\,\cdot}](y)
 =e^{-4\pi^2a k^2s_j^2}e^{-2\pi i ks_jy},
$$
the Fourier expansion of  $K_{\theta_j}$ gives
$$
\begin{aligned}
 P_a[K_{\theta_j} (x-s_j\,\cdot)](y)
 &=\sum_{k\in\Z} e^{-4\pi^2k^2(\theta_j+ as_j^2)}e^{2\pi i k(x-s_jy)}\\
 &=K_ \tau(x-s_jy),
\end{aligned}
$$
where we used $\theta_j+as_j^2=\tau$.  Then, averaging over $j$, we have 
$$
 (P_aF_x)(y)=\frac1M\sum_{j=1}^M K_\tau(x-s_jy).
$$
Since $F\le F_x$ and $P_a$ preserves order,  $P_aF\le P_aF_x$ for every $x\in\T$.
Taking the minimum over $x$ gives
$$
 P_aF(y)\le\min_{x\in\T}(P_aF_x)(y)=B(y).
$$
Hence $P_a(\log g)= L(1-P_aF)\ge L(1-B)$.  By symmetry of $K_a$,
\begin{equation}\label{start}
 \int_{\T}u_a\log  g\dd y
 =\int_{\T}P_a(\log g) \dd\mu
 =L\int_{\T}(1-P_aF) \dd\mu
 \ge L\left(1-\int_{\T} B \dd\mu\right).
\end{equation}

\smallskip
\noindent\emph{Terminal value.}
For $0\le w\le1$, convexity and  $(x+y)^2\le 2x^2+ 2y^2$  then give 
$$
 M^{w/2}\le1-w+w \sqrt M,\qquad M^w\le2(1-w)^2+2Mw^2\le 2+2Mw^2.
$$
With $w\coloneqq  1-F(y)$ and $d\coloneqq b-a$, we use $P_d1 =1$ to get
$$
 v_b=P_dg\le2+2M P_d\big((1-F)^2\big).
$$
We claim that
\begin{equation}\label{variance}
 \norm{P_d((1-F)^2)}_\infty\le\frac{C_0}{M\tau}.
\end{equation}
The  constants $C_0,C_1,\ldots$ are  independent of  $\mu$ and  all other parameters.

For $k\in\Z\setminus\{0\}$, set
$$
 S_k(y)\coloneqq     \frac1M\sum_{j=1}^M e^{-4\pi^2 k^2\theta_j}e^{-2\pi i k s_j y}.
$$
Since $|S_k(y)|\le e^{-2\pi^2\tau k^2}$,   the series $F_x(y)-1=\sum_{k\ne0}\ee{kx}S_k(y)$ converges absolutely and uniformly. Thus
$$
 0\le1-F(y)=\max_{x\in\T}(1-F_x(y))\le\sum_{k\ne0}|S_k(y)|.
$$
Each $(j,\ell)$  term in $|S_k|^2$ has frequency  $-k(s_j-s_\ell)$.   Since $\theta_j+\theta_\ell\ge\tau$,
\begin{align*}
 P_d(|S_k|^2) (y)
 &=\frac1{M^2} \sum_{j,\ell=1}^M
 e^{-4\pi^2k^2  (\theta_j+\theta_\ell+  d(s_j-s_\ell)^2)}
 e^{-2\pi i k(s_j-s_\ell)y}\\
 &\le\frac{e^{-4\pi^2 \tau k^2}}{M^2}
 \sum_{j,\ell=1}^M  e^{-4\pi^2 d k^2(s_j-s_\ell)^2}.
\end{align*}
For $j> \ell$, \eqref{sep} gives $s_j-s_\ell \ge N(j-\ell-1/2)\ge N(j-\ell)/2$.
Since $d=b(1-M^{-2}) \ge  3\tau/(32N^2)$, symmetry gives
$$
 d(s_j-s_\ell)^2 \ge \frac{3\tau}{128}(j-\ell)^2 .
$$
Every  difference $n=j-\ell$ occurs at most  $M$-times. Hence
$$
 P_d(|S_k|^2)(y)
 \le \frac{e^{-4\pi^2\tau k^2}}M\sum_{n\in\Z}  e^{-3\pi^2\tau k^2n^2/32}
 \le\frac{C_1  e^{-4\pi^2\tau k^2}}M
 \left(1+\frac1{|k|\sqrt\tau}  \right).
$$

The last inequality  follows from 
$$
 \sum_{n\in\Z}e^{-hn^2}\le1+2\int_0^ \infty  e^{-hz^2}\dd z=1+ \sqrt{\pi/h}\qquad(h>0).
$$

Now, by uniform convergence, we use   the triangle inequality in $L^2(\T,K_d(y-z)\,dz)$.  Since $S_{-k}=\overline{S_k}$, we have   
\begin{align*}
 \big(P_d((1-F)^2)(y)\big)^{1/2}
 &\le\sum_{k\ne 0} \big(P_d(|S_k|^2)(y)\big)^{1/2}\\
 &\le\frac{C_2}{\sqrt M} \sum_{k\ge1}  e^{-2\pi^2\tau k^2}
  \big(1+(k\sqrt\tau)^ {-1/2}\big).
\end{align*}  
Since $\psi(z) \coloneqq e^{-2\pi^2z^2} (1+z^{-1/2})$ is decreasing and integrable  on $(0,\infty)$,
$$
 \sqrt\tau\sum_{k\ge1}\psi(k\sqrt\tau)\le\int_0^\infty\psi(z)\dd z .
$$
Thus $\big(P_d((1-F)^2)(y)\big)^{1/2} \le C_3/\sqrt{M\tau}$ uniformly in $y$.  This proves  \eqref{variance}.

With $C\coloneqq2\max\{1,C_0\}$, \eqref{variance} and $\int_{\T}u_b\dd y=1$ give
$$
 v_b\le2+2C_0/\tau\le C(1+\tau^{-1}),\quad
 \int_{\T}u_b\log v_b\dd y\le\log\! \big(C(1+\tau^{-1})\big).
$$
Use this bound and \eqref{start} in \eqref{relative}, then we have proved   \eqref{finite}.
\end{proof}

We now prove Theorem~\ref{thm:main}.

\begin{proof}[Proof of Theorem~\ref{thm:main}]
Fix $\tau>0$ and an integer $M\ge2$.   Set $\eta \coloneqq1/(2M)$ and $N\coloneqq\lceil R_0(\eta)\rceil$.
For $1\le j\le M$, we have $jN\ge R_0 (\eta)$   and $(1+\eta)jN  \le(j+1/2)N$. By \eqref{gaps}  with $R=jN$,
$$
 s_j\coloneqq\min\big(\mathcal S\cap[jN,(j+1/2)N]\big)
$$
is well defined. Then \eqref{sep} holds and $\push{s_j}\mu=\mu$. Thus for every $x\in\T$,
$$
 \int_{\T}B\dd\mu
 \le\frac1M\sum_{j=1}^M\int_{\T}K_\tau(x-s_jy)\dd\mu(y)
 =\int_{\T}K_\tau(x-z)\dd\mu(z)=u_\tau(x).
$$
Since $\log(b/a)=2\log M$, \eqref{finite} and \eqref{diss} give
\begin{equation}\label{critical}
 \begin{aligned}
  1-u_\tau(x)&\le1-\int_{\T}B\dd\mu\\
  & \le\frac1{2\log M}\int_a^b\J(t)\frac{dt}{t}
       +\frac{ \log(C(1+\tau^{-1}))} {\log M}\\
  &\le\J_*+ \frac{ \log(C(1+\tau^{-1}))}{ \log M}. 
 \end{aligned}
\end{equation}
Letting $M\to\infty$   with $\tau$ fixed gives $u_\tau(x)\ge 1-\J_*$. Thus $1-\J_*\le c$ by  \eqref{weight}.
Propositions~\ref{prop:digit} and~\ref{prop:limit}  complete \eqref{chain}, so equality holds throughout.   The limit follows from \eqref{full}.
\end{proof}

We are ready to prove Rudolph--Johnson rigidity theorem.

\begin{proof}[Proof of Corollary~\ref{cor:RJ}]
If $c=0$,  then \eqref{BourId} implies $h_{\mu}(T_p)= h_{\mu}(T_q)=0$. 

If $c>0$, then $\mu\ge c\lambda$ and  $f\coloneqq d\lambda/d\mu\le1/c$.
For $r=p,q$,  invariance of $\mu$ and $\lambda$ gives
$$
 \int_{\T}  f(f\circ T_r)\dd\mu
 =\int_{\T} f\circ T_r\dd \lambda
 =\int_{\T}   f\dd\lambda
 =\int_{\T} f^2\dd\mu
 =\int_{\T}  (f\circ T_r)^2\dd\mu.
$$
Thus $\int_{\T}|f-f\circ T_r|^2\dd\mu=0$ for $r=p,q$,  so each set $\{f> t\}$ is invariant   under both maps.
 By joint ergodicity, we have $f=\text{const.}$ a.e.. Since  $\int_{\T}f\dd \mu=1$, then $f=1,$ a.e.  and $\mu=\lambda$.
\end{proof}

\section{Furstenberg's measure conjecture and the heat equation}\label{sec:conjecture}
In this section, we prove Proposition~\ref{prop:equiv}.

\begin{proof}[Proof of Proposition~\ref{prop:equiv}]
\emph{Initial measure.}
Let $u$ solve \eqref{class}. By compactness of $\T$, the measures $u(t_n,x) \,dx$ converge weakly to a probability measure $\mu$
along some sequence $t_n\downarrow   0$. Fix $t>0$. For $t_n<t$, uniqueness for the heat equation gives
$$
 u(t,x) = \int_{\T}  K_{t-t_n}(x-y)u(t_n, y)\dd y .
$$
Since $K_{t-t_n}\to K_t$ uniformly  and each measure is probability,  weak convergence gives $u_t=P_t\mu$.
By Section~\ref{sec:digits}, $u_t\,dx\to \mu$ weakly as $t\downarrow 0$,   so the initial measure is unique.

For $r=p,q$, \eqref{scale} and \eqref{class} give
$$
 \big(P_{r^2t}(\push r\mu)\big)(rx)=\av_r u_t(x)=  u(r^2t,rx) = P_{r^2t}\mu (rx).
$$
Since $T_r$ is onto, $P_{r^2t}(\push r\mu)=P_{r^2t}\mu$. Taking weak limits as $t\downarrow0$ gives $\push r\mu=\mu$.
Conversely,  if $\mu$ is a common invariant probability measure,  then $u_t=P_t\mu$ is smooth,  positive and of mass one.
By \eqref{scale}, $\av_r u_t(x)=u_{r^2t}(rx)$, as required in \eqref{class}.

\smallskip
\noindent\emph{The two limits.}
  For the heat kernel form of Wiener's criterion, see Bj\"orklund and Fish \cite[Lemma~2.1, p.~2171]{BF}.
Expanding the square and using symmetry and $K_t*  K_t = K_{2t}$, we get
$$
 A_u(t)=  \iint_{\T^2} \sqrt{8\pi t}\,  K_{2t}(y-z)\dd\mu(y) \dd \mu(z).
$$
For $x \in[-1/2,1/2]$,
$$
 \sqrt{8\pi t}  \,K_{2t}(x)=\sum_{m\in\Z} e^{-(x+m)^2/ (8t)}
 \longrightarrow  \mathbf 1_{\{0\}}(x) \qquad(t\downarrow 0).
$$
For $0<t\le 1$, the $m=0$ term is at most one. The other terms are bounded by the summable sequence  $e^{-(|m|-1/2)^2/8}$. Applying 
Dominated convergence in the sum,  and then in the  integral,  we have
\begin{equation}\label{atoms}
 \lim_{t \downarrow 0} A_u(t)
 =(\mu\otimes\mu)\{(y,z):y=z\}
 =\int_{\T}\mu(\{y\}) \dd \mu(y)
 =\sum_{z:\,\mu(\{z\})>0}  \mu(\{z\})^2.
\end{equation}
The atoms form a countable set,   since $\#\{y: \mu(\{y\})\ge 1/n\}\le n$ for each $n\ge 1$.  
By Theorem~\ref{thm:main},
$$
 \lim_{t\downarrow0}\J_u(t)=1-c=1-\alpha_p=1-\alpha_q .
$$

\smallskip
\noindent\emph{Equivalence.}
By \eqref{atoms}, $A_u(t)\to0$ as $t\downarrow0$ exactly when $\mu$ has no atoms.
Since $P_t\lambda=1$ and $\mu$ is unique, $u\equiv1$ exactly when $\mu=\lambda$.
This proves (i)$\Leftrightarrow$(ii). Since $\J_u(t)=0$ for $u\equiv1$, (ii) implies (iii).

If (i) fails, we can  choose  a nonatomic common invariant probability measure $\mu\ne\lambda$. Then $c< 1$ and
$$
\rho \coloneqq \frac{\mu-c\lambda}{1-c}
$$
is a common invariant probability measure. Since $\rho\le\mu/(1-c)$, it has no atoms.
If $\rho\ge\gamma\lambda$ for some $\gamma>0$, then $\mu\ge(c+(1-c)\gamma)\lambda$, contradicting the maximality of $c$. 
Thus the constant $c$ for $\rho$ is zero. By \eqref{atoms} and \eqref{BourId}, $v(t,\cdot)\coloneqq P_t\rho$ satisfies \eqref{limits}.
Thus (iii) fails, proving (iii)$\Rightarrow $(i).

Now we have completed the proof.
\end{proof}

\section*{Generative AI use.}
The author identified a connection between  the  heat flow and Furstenberg's measure conjecture. OpenAI's Codex was then used
to help fill in the details of several estimates,   check the proofs, and translate the manuscript.

The author wrote this  manuscript and  takes full responsibility for the content.

\end{document}